\RequirePackage{fix-cm}
\documentclass[USenglish]{article}
\usepackage[utf8]{inputenc}
\usepackage[USenglish]{babel}
\babelprovide[import]{ngerman}
\usepackage[big,online]{dgruyter}
\usepackage{lmodern,microtype}
\usepackage{xcolor}
\makeatletter
\AtBeginDocument{\sbox\dg@wordmark{}}
\makeatother
\usepackage[numbers,square,sort&compress]{natbib}
\usepackage{amsmath,amssymb,amsfonts,graphicx,booktabs,array,float,multirow}
\newcommand{\N}{\mathbb N}
\newcommand{\R}{\mathbb R}
\newcommand{\del}{\partial}
\newcommand{\OmegaT}{\Omega\times(0,T)}
\newcommand{\dt}{\Delta t}
\newcommand{\safeincludegraphics}[2][]{\includegraphics[#1]{#2}}
\begin{document}
\articletype{Research Article}
\title{An implicit flux-corrected transport method for Richards' equation}
\runningtitle{Implicit FCT for Richards' equation}
\def\Authand{ and }
\def\Authands{ and }
\author{Lars Dielmann}
\author*{Dmitri Kuzmin}
\author{Christopher E. Kees}
\runningauthor{L. Dielmann, D. Kuzmin, and C. E. Kees}
\abstract{We present an implicit flux-corrected transport method for the mixed form of Richards' equation discretized by continuous finite elements. Conservative antidiffusive fluxes combine the robustness of a mass-lumped upwind scheme with the accuracy of a Galerkin approximation. Nodal-variation prelimiting is designed to suppress spurious pressure-head oscillations, while a Zalesak-type limiter imposes global saturation bounds on the corrected water-content datum. The resulting nonlinear problem retains pressure head as the primary unknown and avoids ill-conditioned inversion of the water-content function. Pairwise flux cancellation preserves the discrete water balance. The final implicit problem combines the monotone low-order operator with the limited antidiffusive correction and preserves global saturation bounds. An iterative $L$-scheme provides a derivative-free defect-correction solver for the nonlinear systems. Numerical experiments demonstrate approximately second-order convergence under coupled space--time refinement and improved resolution of wetting fronts compared with the low-order scheme.}
\keywords{Richards' equation, finite elements, flux-corrected transport, bound preservation, defect correction, $L$-scheme}
\classification[MSC 2010]{65M60, 65M12, 76S05}
\makeatletter\let\AB@affillist\@empty\makeatother
\maketitle
\enlargethispage{5pt}

\section{Introduction}

Variably saturated flow in porous media is commonly modeled by Richards' equation \cite{Richards1931}, which combines mass conservation with Darcy's law extended to partially saturated media. Its numerical approximation is challenging because the pressure head, saturation, and hydraulic conductivity are nonlinearly coupled, and because degeneracy may occur near limiting saturation states. A detailed review of the mathematical structure of Richards' equation and of the associated numerical difficulties is given by Farthing and Ogden~\cite{Farthing2017}.

For the mixed form of Richards' equation, Celia et al.~\cite{Celia1990} developed a robust mass-conservative Galerkin finite element method based on mass lumping. Forsyth \cite{Forsyth1991} and Forsyth and Kropinski \cite{Forsyth1997} combined mass lumping with edge-based upwinding of the relative permeability and analyzed monotonicity criteria for control-volume finite element (CVFE) discretizations. Their analysis shows that oscillation-free approximations depend not only on mass lumping and implicit time stepping but also on the sign of the edge transmissibilities, the direction of the numerical fluxes, and the choice of inter-nodal or equivalent hydraulic conductivities; see also \cite{BELFORT2013202}. Kees et al.~\cite{Kees2008} proposed a locally conservative stabilized finite element method for unstructured meshes using a variational multiscale formulation and post-processing. Ait Hammou Oulhaj et al.~\cite{Oulhaj2018} analyzed a nonlinear CVFE scheme for Richards' equation with anisotropy and proved preservation of the physical saturation bounds, capillary-energy control, and convergence. This result is especially relevant because it shows how a monotone low-order Richards solve can be constructed even in settings in which a linear two-point positive-transmissibility discretization is too restrictive.

Monotone linear two-point discretizations may be unavailable for general anisotropic diffusion tensors and meshes that do not satisfy classical angle conditions. Alternative low-order building blocks include multipoint flux approximation (MPFA) methods, nonlinear finite-volume corrections, and entropy-diminishing finite-volume or CVFE schemes for anisotropic diffusion and degenerate parabolic equations \cite{Klausen2008,DroniouLePotier2011,Cances2013,CancesGuichard2016,Schneider2017}.

Monotone first-order schemes provide robustness and satisfy discrete maximum principles, but they are often too diffusive for accurate resolution of sharp wetting fronts. Higher-order Galerkin discretizations improve accuracy in smooth regions but may generate spurious extrema. For standard continuous finite element methods, local maximum principles are difficult to enforce near steep fronts. In simulations of infiltration into initially dry soil, this may result in oscillations of both pressure head and saturation and violations of local solution bounds. For the van Genuchten--Mualem law used below, the nodal water contents nevertheless remain within the global constitutive bounds for every finite pressure head.

The flux-corrected transport (FCT) methodology, introduced by Boris and Book \cite{Boris1973} and generalized to multiple space dimensions by Zalesak \cite{Zalesak1979}, provides a systematic way to correct a robust low-order approximation using limited antidiffusive fluxes. In the finite element context, further generalizations of FCT led to a large family of algebraic flux correction (AFC) schemes for hyperbolic and convection-dominated conservation laws; see \cite{KuzminTurek2002,Kuzmin2012AFCI,Kuzmin2023} for reviews and further developments. Recently, Barua et al.~\cite{Barua2026} applied FCT ideas to Richards' equation. In their FCT method, the predictor stage is obtained from an implicit low-order Richards solve, whereas the FCT correction is applied explicitly to the nodal saturation. If pressure-head values are then needed, one has to recover them from the flux-corrected saturation, essentially by applying the inverse of the water-content function. This recovery may be ill-conditioned, especially near residual or saturated states, since a small perturbation of the corrected saturation may then correspond to a large perturbation of the recovered pressure. The implicit formulation that we propose in the present paper avoids this separate recovery step. The flux-corrected saturation is used as a bounded right-hand-side datum for the implicit update. The pressure head is obtained as the solution of a nonlinear algebraic system.

Numerical solutions of Richards' equation are usually advanced in time by implicit methods to cope with degeneracy and strong nonlinearities. We therefore incorporate the limited antidiffusive fluxes into the right-hand side of an implicit problem for the pressure head, retaining the monotone low-order operator on the left-hand side. The algebraic structure used here follows the defect-correction FCT methodology of Kuzmin and Turek~\cite{KuzminTurek2002}. We adapt their design philosophy to Richards' equation by constructing a mass-lumped, upwinded, monotone low-order discretization as in~\cite{Oulhaj2018,Forsyth1991,Forsyth1997} and combining it with the continuous Galerkin discretization in a manner that leads to a flux-corrected nonlinear system.

The resulting fully discrete problem can be viewed as a monotone low-order Richards solve with a flux-corrected old saturation on the right-hand side. Thus the limiter is not merely a post-processing device; it constructs admissible data for the next implicit solve. This interpretation allows the pressure head to remain the primary nonlinear unknown, while bound constraints are imposed on the physically bounded saturation. The present implementation uses a two-point low-order operator with nonnegative transmissibilities. Replacing it by the nonlinear anisotropy-robust CVFE operator proposed in~\cite{Oulhaj2018}, or by another monotone nonlinear flux, is a natural extension.

The nonlinear algebraic systems are solved by a customized $L$-scheme, a stabilized fixed-point iteration in which the nonlinear storage term is regularized by an artificial relaxation term. This solution strategy can be interpreted as pseudo-time stepping within the nonlinear iteration. Compared with Newton's method, the $L$-scheme is typically slower close to the solution but considerably more robust, since it does not require derivatives of the constitutive laws and can converge from coarse initial guesses. For Richards' equation, this type of linearization was introduced by Slodi\v{c}ka~\cite{Slodicka2002} and Pop et al.~\cite{Pop2004}, and later studied systematically by List and Radu~\cite{ListRadu2016}. Under standard monotonicity and Lipschitz assumptions and for sufficiently large values of the stabilization parameter and suitable time steps, the $L$-scheme is globally convergent at a linear rate. Modified and adaptive variants can improve efficiency, for example by changing the stabilization strategy or switching between the $L$-scheme and Newton iterations~\cite{MitraPop2019,StokkeMitraStorvikBothRadu2023}.

The paper is organized as follows. Section~\ref{Section: Problem Statement} states the model problem and the constitutive assumptions. Section~\ref{Section: Finite Element Method} introduces the continuous Galerkin discretization. Section~\ref{sec:low-order} recalls the upwinded mass-lumped low-order scheme. Section~\ref{sec:fct} derives the implicit FCT correction and establishes the global bound preservation property of the saturation limiter. Section~\ref{sec:solver} describes the nonlinear solution strategy. Numerical examples are presented in Section~\ref{sec:numerics}, followed by conclusions in Section~\ref{sec:conclusions}.

\section{Problem statement}\label{Section: Problem Statement}

Let $\Omega\subset\R^d$, $d\in\{1,2\}$, be a bounded polygonal domain and let $T>0$. We consider the mixed form of Richards' equation in $\OmegaT$. With inhomogeneous Dirichlet data on $\partial\Omega_D$, homogeneous Neumann data on $\partial\Omega_N$, and initial pressure $p_0$, the problem reads
\begin{equation}\label{Eq: RichardsEq-hydraulic-head}
\begin{aligned}
  \del_t s(p)-\nabla\cdot\bigl(\eta(p)\nabla u\bigr)&=0 &&\text{in }\OmegaT,\\
  p(\cdot,0)&=p_0 &&\text{in }\Omega,\\
  p&=p_{\Gamma_D} &&\text{on }\partial\Omega_D\times(0,T),\\
  \eta(p)\nabla u\cdot \mathbf n&=0 &&\text{on }\partial\Omega_N\times(0,T).
\end{aligned}
\end{equation}
Here $p$ denotes pressure head, $s(p)$ denotes the volumetric water content or saturation variable used in the storage term, and $\eta(p)$ is the hydraulic conductivity. The hydraulic head is
\begin{equation}\label{Def:u}
  u(\mathbf x,t)=p(\mathbf x,t)+z(\mathbf x),
\end{equation}
where $z(\mathbf x)$ is the vertical coordinate oriented opposite to the gravitational acceleration. Pressure head and elevation are expressed in the same units; dimensional pressure divided by $\rho g$ gives the pressure head.

We use the van Genuchten--Mualem constitutive laws \cite{Genuchten1980,Mualem1976}. The water-content function is
\begin{equation}\label{Eq:theta-genuchten-mualem}
  s(p)=
  \begin{cases}
    \theta_R+(\theta_S-\theta_R)S_e(p), & p<0,\\
    \theta_S, & p\ge 0,
  \end{cases}
\end{equation}
and the hydraulic conductivity is
\begin{equation}\label{Eq:eta-genuchten-mualem}
  \eta(p)=
  \begin{cases}
    \eta_S S_e(p)^\ell\left[1-\left(1-S_e(p)^{1/m}\right)^m\right]^2, & p<0,\\
    \eta_S, & p\ge 0.
  \end{cases}
\end{equation}
The effective saturation is
\begin{equation*}
  S_e(p)=\left[1+(\alpha |p|)^n\right]^{-m}, \qquad m=1-\frac1n.
\end{equation*}
The constants $\theta_R$ and $\theta_S$ are the residual and saturated water contents, $\eta_S$ is the saturated hydraulic conductivity, $\alpha>0$ and $n>1$ are material parameters, and $\ell$ is the Mualem pore-connectivity parameter, which is set to 0.5 in this paper.

\section{Finite element discretization}\label{Section: Finite Element Method}

Multiplying \eqref{Eq: RichardsEq-hydraulic-head} by a test function $v$ that vanishes on $\partial\Omega_D$ and integrating by parts gives the weak formulation
\begin{equation}\label{Variational-form:semi-discrete}
  (\del_t s(p),v)+(\eta(p)\nabla u,\nabla v)=0,
\end{equation}
which holds for all admissible test functions $v$.
Here and below, we denote by $(\cdot,\cdot)$ the $L^2(\Omega)$ scalar product,
i.e., $(w,v) := \int_\Omega wv\,\mathrm{d}x$,
with componentwise extension to vector-valued functions.
The boundary integral resulting from integration by parts vanishes because $u$ satisfies the homogeneous Neumann condition on $\partial\Omega_N$, while $v$ vanishes on $\partial\Omega_D$.

\subsection{Discretization in space}

Let $\mathcal T_h=\{K_e\}_{e=1}^{E_h}$ be a conforming finite element mesh corresponding to a computational domain $\Omega_h\approx\Omega$ with $\overline\Omega_h=\bigcup_{K\in\mathcal T_h}K$. On quadrilateral meshes we use continuous bilinear finite elements; on simplicial meshes the analogous continuous piecewise-linear space can be used. We denote this conforming space by
\begin{equation*}
  V_h=\{v_h\in H^1(\Omega_h): v_h|_K\in\mathbb Q_1(K)\ \text{for all }K\in\mathcal T_h\}\subset H^1(\Omega_h).
\end{equation*}
Let $\{\varphi_i\}_{i=1}^{N_h}$ be the nodal basis of $V_h$. We consider the
finite element approximations
\begin{equation}\label{Def:linear-combinations}
  u_h=\sum_{i=1}^{N_h}u_i\varphi_i,\qquad
  p_h=\sum_{i=1}^{N_h}p_i\varphi_i,\qquad
  v_h=\sum_{i=1}^{N_h}v_i\varphi_i.
\end{equation}
The nonlinear storage term is approximated by the nodal interpolant
\begin{equation*}
  s_h:=\sum_{i=1}^{N_h}s(p_i)\varphi_i.
\end{equation*}
Taking $v_h=\varphi_i$ in \eqref{Variational-form:semi-discrete} yields the semi-discrete algebraic system
\begin{equation}\label{eq:semidiscrete-expanded}
  \sum_{j=1}^{N_h}(\varphi_j,\varphi_i)\,\del_t s(p_j)
  +\sum_{j=1}^{N_h}\bigl(\eta(p_h)\nabla\varphi_j,\nabla\varphi_i\bigr)u_j=0.
\end{equation}
With the consistent mass matrix $M=(m_{ij})$ and nonlinear stiffness matrix $A(p_h)=(a_{ij}(p_h))$ defined by
\begin{equation}\label{Matrizen:standard-galerkin}
  m_{ij}=(\varphi_j,\varphi_i),\qquad
  a_{ij}(p_h)=\bigl(\eta(p_h)\nabla\varphi_j,\nabla\varphi_i\bigr),
\end{equation}
we can write \eqref{eq:semidiscrete-expanded} as
\begin{equation}\label{Matrix-form:ho-semi-discrete}
  M\frac{\mathrm d}{\mathrm dt}s(p_h)+A(p_h)u(p_h)=0.
\end{equation}
The matrices $M$ and $A(p_h)$ are assembled from element contributions. Dirichlet boundary values are imposed strongly in the standard way, by adjusting rows and columns of the assembled system. The equations below are understood to be written for free nodal values. On the unconstrained nodal space, the stiffness matrix $A(p_h)$ is symmetric and has zero row sums because constants have zero gradient. This structural property is used below when contributions of discrete diffusion operators are decomposed into fluxes.

\subsection{Discretization in time}\label{SubSec:time-disc}

Let $N\in\N$, $\dt=T/N$, and $t_n=n\dt$ for $n=0,\ldots,N$. The two-level $\Theta$-method applied to \eqref{Matrix-form:ho-semi-discrete} gives
\begin{equation}\label{Matrix-form:ho-fully-discrete}
  M\frac{s(p^{n+1})-s(p^n)}{\dt}
  =-\left[\Theta A(p^{n+1})u(p^{n+1})+(1-\Theta)A(p^n)u(p^n)\right],
\end{equation}
where $\Theta\in[0,1]$. The choices $\Theta=1$ and $\Theta=1/2$ correspond to implicit Euler and Crank--Nicolson time stepping, respectively.
The continuous Galerkin discretization~\eqref{Matrix-form:ho-fully-discrete} serves as the high-order target for FCT.

For $\Theta>0$, the fully discrete problem~\eqref{Matrix-form:ho-fully-discrete} is a nonlinear algebraic system for the unknown pressure vector $p^{n+1}$, since both the storage term $s(p^{n+1})$ and the stiffness matrix $A(p^{n+1})$ depend on the new pressure head. We solve this system using the fixed-point/defect-correction iteration described in Section~\ref{sec:solver}.

\section{First-order upwind scheme}\label{sec:low-order}

The standard Galerkin discretization is not monotone in general and may produce nonphysical oscillations. We therefore use a mass-lumped, upwinded low-order method of control-volume finite element type. This method uses the monotonicity mechanism of \cite{Forsyth1991,Forsyth1997}. The hydraulic conductivity is evaluated upstream with respect to the discrete hydraulic-head difference, and the off-diagonal transmissibilities are required to have the sign pattern of an M-matrix. It can be regarded as a two-point counterpart of the nonlinear CVFE framework analyzed in \cite{Oulhaj2018}, with nonnegative transmissibilities. Let
\begin{equation*}
  m_i=\sum_{j=1}^{N_h}m_{ij},\qquad M_L=(\delta_{ij}m_i),\qquad
  q_{ij}=(\nabla\varphi_j,\nabla\varphi_i).
\end{equation*}
For bound preservation, we assume
\begin{equation}\label{eq:transmissibility-sign}
 q_{ij}\le0\qquad\text{for all }i\ne j.
\end{equation}
Thus the edge transmissibilities $-q_{ij}$ are nonnegative. The upwind operator remains nonlinear because its coefficients depend on the pressure head and on the direction of the hydraulic-head difference.

The entries of the upwind stiffness matrix $\widetilde A=(\widetilde a_{ij})$ are defined for $i\ne j$ by
\begin{equation}\label{Matrizen:Low-Order}
  \widetilde a_{ij}=\eta_{ij}q_{ij},
\end{equation}
where
\begin{equation}\label{eq:upwind-eta}
  \eta_{ij}=\begin{cases}
    \eta(p_i), & q_{ij}(u_i-u_j)\leq 0,\\
    \eta(p_j), & q_{ij}(u_i-u_j)>0.\\

  \end{cases}
\end{equation}
The diagonal is chosen so that the row sums vanish,
\begin{equation*}
  \widetilde a_{ii}=-\sum_{j\ne i}\widetilde a_{ij}.
\end{equation*}

The fully discrete low-order scheme using the $\Theta$-method for numerical time integration reads
\begin{equation}\label{Matrix-form:lo-Theta-fully-discrete}
  M_L\frac{s(p^{n+1})-s(p^n)}{\dt}
  =-\left[\Theta\widetilde A(p^{n+1})u(p^{n+1})+(1-\Theta)\widetilde A(p^n)u(p^n)\right].
\end{equation}
The monotonicity arguments of the analysis carried out in \cite{Oulhaj2018,Forsyth1991,Forsyth1997} are formulated for implicit Euler time stepping. We therefore use $\Theta=1$ for the low-order method, which becomes
\begin{equation}\label{Matrix-form:lo-fully-discrete}
  M_L\frac{s(p^{n+1})-s(p^n)}{\dt}=-\widetilde A(p^{n+1})u(p^{n+1}).
\end{equation}
This scheme is first-order accurate but robust and bound-preserving. For the nonlinear two-point operator used here, the off-diagonal entries of the transmissibility matrix must have the sign pattern required by the discrete maximum principle. This condition is satisfied, for example, for isotropic coefficients on meshes with suitable angle properties, but it is restrictive for full anisotropic tensors and highly distorted grids. The paper of Ait Hammou Oulhaj et al.~\cite{Oulhaj2018} is important in this respect because it shows that nonlinear CVFE fluxes can restore positivity and nonlinear stability for Richards' equation with anisotropy without imposing the same mesh restrictions. The defect-correction FCT framework to be presented below can, in principle, be combined with such a nonlinear low-order operator, or with other monotone finite-volume corrections \cite{DroniouLePotier2011,Cances2013,Schneider2017}. However, this extension is outside the scope of the present paper.

For a given state $p$, the algebraic difference between
the low-order method \eqref{Matrix-form:lo-fully-discrete}
and the high-order method \eqref{Matrix-form:ho-fully-discrete} is
\begin{equation}\label{Matrix-form:flux-difference}
  \mathbf f(p)=(M_L-M)\frac{s(p)-s(p^n)}{\dt}
  +\left[\widetilde A(p)-\Theta A(p)\right]u(p)
  -(1-\Theta)A(p^n)u(p^n).
\end{equation}
Adding $\mathbf f(p^{n+1})$ to the right-hand side of \eqref{Matrix-form:lo-fully-discrete} formally recovers the high-order method \eqref{Matrix-form:ho-fully-discrete}. The role of the limiter introduced below is to add only as much of this antidiffusive correction as is compatible with the prescribed water-content bounds and nodal-variation control.

\section{Implicit flux-corrected transport scheme}\label{sec:fct}

On the full nodal space, i.e., before imposing the Dirichlet constraints, the matrices $M_L-M$ and $A$ are symmetric and have zero row sums. The upwind matrix $\widetilde A$ also has zero row sums and is symmetric except possibly for edges with $u_i=u_j$, whose contributions $\widetilde a_{ij}(u_j-u_i)$ vanish. Therefore, all three matrices behave like discrete diffusion operators in the sense of Kuzmin and Turek \cite{KuzminTurek2002}, and the components of \eqref{Matrix-form:flux-difference} can be decomposed into antisymmetric numerical fluxes as follows:
\begin{equation}\label{eq:flux-decomposition}
  f_i=\sum_{j\ne i} f_{ij},\qquad f_{ij}=-f_{ji}.
\end{equation}
Let $p^H$ denote the high-order approximation to $p(t_{n+1})$. A superscript $H$ indicates that a coefficient is evaluated at $p^H$, whereas a superscript $n$ indicates evaluation at the previous time level. If the high-order system uses
the $\Theta$-method for time integration, the raw antidiffusive flux is given by
\begin{equation}\label{Limiter:Fluxes}
  f_{ij}=m_{ij}\left(\dot s_i^H-\dot s_j^H\right)
  -\widetilde a_{ij}^H(u_i^H-u_j^H)
  +\Theta a_{ij}^H(u_i^H-u_j^H)
  +(1-\Theta)a_{ij}^n(u_i^n-u_j^n),
\end{equation}
where
\begin{equation*}
  \dot s_i^H=\frac{s(p_i^H)-s(p_i^n)}{\dt}.
\end{equation*}
For the implicit Euler version of the high-order scheme,
\eqref{Limiter:Fluxes} reduces to
\begin{equation}\label{eq:flux-implicit-euler}
  f_{ij}=m_{ij}\left(\dot s_i^H-\dot s_j^H\right)
  +\left(a_{ij}^H-\widetilde a_{ij}^H\right)(u_i^H-u_j^H).
\end{equation}

The limiting procedure has two objectives: to suppress spurious oscillations in the pressure head and to enforce the global physical bounds for the water content. We address these objectives in two stages. The first stage prelimits the fluxes $f_{ij}$ using a sensor based on local variations of $p$. The limiting criterion for the second stage is based on the global discrete maximum principle for $s$.

Let $\mathcal N_i^*=\{j\ne i:m_{ij}>0\}$ be the algebraic stencil of node $i$, excluding $i$ itself. Following Barrenechea et al.~\cite{Barrenechea2017}, we first define the
nodal variation sensors
\begin{equation}\label{Limiter: NV-nodal alpha}
 \alpha_i^{nv}(p^H)=1-\psi\left(
 \frac{\left|\sum_{j\in\mathcal N_i^*}(p_i^H-p_j^H)\right|}
 {\sum_{j\in\mathcal N_i^*}|p_i^H-p_j^H|}\right)
\end{equation}
such that $\alpha_i^{nv}=0$ if $p_i^H$ is a nonconstant local maximum or minimum.
In the case $\sum_{j\in\mathcal N_i^*}|p_i^H-p_j^H|=0$, we set $\alpha_i^{nv}=1$.
Otherwise, we use \eqref{Limiter: NV-nodal alpha} with the steepener
$\psi(r)=r^3$. Alternative definitions of $\alpha_i^{nv}$ and a
presentation of the underlying
design principles can be found
in \cite[Chap.~3]{Kuzmin2023}.

Applying the symmetric edge correction factors
\begin{equation}\label{Limiter: NV-alpha}
  \alpha_{ij}^{nv}=\min(\alpha_i^{nv},\alpha_j^{nv})=\alpha_{ji}^{nv}
\end{equation}
to the antisymmetric fluxes $f_{ij}=-f_{ji}$, we obtain their prelimited counterparts
\begin{equation}\label{Limiter: NV-fluxes}
 \bar f_{ij}=\alpha_{ij}^{nv}f_{ij}=-\bar f_{ji},
\end{equation}
which vanish if either endpoint is a nonconstant local extremum of the predictor. This preliminary adjustment is motivated by the analysis of monolithic algebraic flux correction schemes in~\cite{Barrenechea2017,Kuzmin2023}. In the present context, it aims to ensure numerical admissibility (lack of spurious oscillations) before actual limiting.

At a nonconstant local extremum $p_i^H$, the
sensor $\alpha_{i}^{nv}$ 
deactivates the incident antidiffusive fluxes, leaving the diffusive contribution of the low-order operator. More generally, it reduces antidiffusion where the nodal variations indicate an extremum and retains more of the high-order correction where these variations are balanced. This selective prelimiting
uses \eqref{Limiter: NV-nodal alpha} as a shock detector and
dampens spurious oscillations in the pressure head $p$. Since the water content is monotone in $p$, oscillations in $s$ are also diminished.

The sensor \eqref{Limiter: NV-nodal alpha}
can be configured to use the hydraulic head $u=p+z$ instead of $p$. In a monolithic steady-state formulation, evaluating $\alpha_{i}^{nv}$ 
 at the unknown solution deactivates antidiffusive fluxes at nonconstant local extrema of $u$, thus preserving the maximum-principle properties of the low-order operator under the corresponding assumptions. Further details on monolithic nodal variation limiters can be found in \cite{Kuzmin2023}.

In the second stage of the limiting procedure, we constrain the saturation to preserve the global physical bounds $s^{\min}$ and $s^{\max}$. For the van Genuchten--Mualem model~\eqref{Eq:theta-genuchten-mualem}, these bounds are given by
\begin{equation}\label{Limiter: Zalesak global bounds}
 s^{\min}=\theta_R,\qquad s^{\max}=\theta_S.
\end{equation}
Assuming $s_i^n\in[s^{\min},s^{\max}]$, the saturation limiting criterion is
\begin{equation}\label{max-principle:local}
 s^{\min}\le s_i^n+\frac{\dt}{m_i}
 \sum_{j\ne i}\alpha_{ij}\bar f_{ij}\le s^{\max}.
\end{equation}
Following Zalesak \cite{Zalesak1979}, we define the auxiliary quantities
\begin{align}\label{eq:zalesak-factors}
  P_i^+&=\sum_{j\ne i}\max(0,\bar{f}_{ij}), &
  P_i^-&=\sum_{j\ne i}\min(0,\bar{f}_{ij}),\\
  Q_i^+&=\frac{m_i}{\dt}(s^{\max}-s_i^n), &
  Q_i^-&=\frac{m_i}{\dt}(s^{\min}-s_i^n),\\
  R_i^+&=\begin{cases}
     \min\left(1,Q_i^+/P_i^+\right),& P_i^+>0,\\
     1,& P_i^+=0,
   \end{cases} &
  R_i^-&=\begin{cases}
     \min\left(1,Q_i^-/P_i^-\right),& P_i^-<0,\\
     1,& P_i^-=0.
   \end{cases}
\end{align}
The limiting coefficient for an antidiffusive flux is
\begin{equation}\label{Zalesak:alpha}
  \alpha_{ij}=
  \begin{cases}
    \min(R_i^+,R_j^-), & \bar{f}_{ij}>0,\\
    \min(R_i^-,R_j^+), & \bar{f}_{ij}<0,\\
    1, & \bar{f}_{ij}=0.
  \end{cases}
\end{equation}
The corrected saturation state to be used as the data in the final update is
\begin{equation}\label{S_FCT}
  s_i^{n,\mathrm{FCT}}=s_i^n+\frac{\dt}{m_i}\sum_{j\ne i}\alpha_{ij}\bar{f}_{ij}.
\end{equation}
The implicit FCT scheme is then defined by
\begin{equation}\label{Matrix-form:FCT-fully-discrete}
  M_L\frac{s(p^{n+1})-s^{n,\mathrm{FCT}}}{\dt}
  =-\widetilde A(p^{n+1})u(p^{n+1}).
\end{equation}
Here $s^{n,\mathrm{FCT}}=(s_i^{n,\mathrm{FCT}})$ is the vector of flux-corrected saturations defined by \eqref{S_FCT}. The method reduces to the monotone low-order scheme \eqref{Matrix-form:lo-fully-discrete} if $\alpha_{ij}\alpha^{nv}_{ij}=0$ for all edges and formally recovers the high-order scheme~\eqref{Matrix-form:ho-fully-discrete} if $\alpha_{ij}\alpha^{nv}_{ij}=1$ for all edges. The nonlinear system
\begin{equation}\label{eq:fct-low-order-with-corrected-data}
  M_L s(p^{n+1})+\dt\,\widetilde A(p^{n+1})u(p^{n+1})
  =M_Ls^{n,\mathrm{FCT}},
\end{equation}
of the final update has
the structure of the low-order method with $s^n$ replaced by the limited datum $s^{n,\mathrm{FCT}}$.

\subsection{Relation to explicit FCT and defect correction}\label{subsec:implicit-vs-explicit}

The final stage~\eqref{Matrix-form:FCT-fully-discrete} of our FCT algorithm for Richards' equation uses a low-order operator with a limited residual correction (cf.~\cite{KuzminTurek2002}). In the prototype proposed by Barua et al.~\cite{Barua2026}, the low-order predictor is computed implicitly, but the antidiffusive FCT correction is applied explicitly to the saturation. If the corrected state is to be represented again in terms of pressure head, one may need a nodal recovery on the unsaturated branch of the form
\begin{equation}
  \label{eq:explicit-pressure-recovery}
p_i^{\mathrm{FCT}}=s^{-1}\bigl(s_i^{n,\mathrm{FCT}}\bigr).
\end{equation}
For the van Genuchten--Mualem law, this inverse is well defined only for $\theta_R<s_i^{n,\mathrm{FCT}}<\theta_S$, with values on the branch $p<0$. At $s=\theta_S$, all $p\ge0$ give the same water content, so pressure cannot be recovered uniquely from saturation alone. The lower endpoint $s=\theta_R$ is approached only as $p\to-\infty$ and is not attained at finite pressure. Even within the open interval, the inverse can be poorly conditioned. Where $s'(p_i)>0$, linearization gives
\begin{equation*}
  \delta p_i \approx \frac{\delta s_i}{s'(p_i)},
\end{equation*}
so the recovery amplifies saturation errors whenever $s'(p_i)$ is small. This situation occurs in nearly dry or nearly saturated regimes and is one of the reasons why pressure-based nonlinear iterations may deteriorate when they are driven by an explicitly corrected saturation field.

The implicit method avoids the standalone inversion \eqref{eq:explicit-pressure-recovery}. The limited fluxes are used only to define the admissible datum $s^{n,\mathrm{FCT}}$, and the new pressure is computed from
\begin{equation*}
  \frac{m_i}{\dt}\left[s(p_i^{n+1})-s_i^{n,\mathrm{FCT}}\right]
  +\sum_{j=1}^{N_h}\widetilde a_{ij}(p^{n+1})u_j(p^{n+1})=0.
\end{equation*}
Thus the nonlinear storage relation remains inside the implicit solve, where it is coupled to the monotone low-order operator. This is the same defect-correction idea that underlies the implicit FCT construction of Kuzmin and Turek \cite{KuzminTurek2002}: the high-order correction is incorporated into the right-hand side in the form of limited antidiffusive fluxes. In the present Richards-equation setting, the limited correction is constructed in water-content variables for the purpose of enforcing global water-content bounds, while the primary unknown of the nonlinear system remains the pressure head. 

\subsection{Global water-content bounds and conservation}

The limiter~\eqref{Zalesak:alpha} enforces the prescribed global bounds for the corrected water-content datum. Indeed,
\begin{equation*}
 \sum_{j\ne i}\alpha_{ij}\max(0,\bar f_{ij})
 \le R_i^+P_i^+\le Q_i^+,
 \qquad
 \sum_{j\ne i}\alpha_{ij}\min(0,\bar f_{ij})
 \ge R_i^-P_i^-\ge Q_i^-.
\end{equation*}
Thus
\begin{equation*}
 Q_i^-\le\sum_{j\ne i}\alpha_{ij}\bar f_{ij}\le Q_i^+,
\end{equation*}
which is equivalent to~\eqref{max-principle:local}. Consequently,
$s_i^{n,\mathrm{FCT}}\in[s^{\min},s^{\max}]$ for every free node. The preliminary and final edge correction factors are symmetric, so that
\begin{equation*}
 \alpha_{ij}\bar f_{ij}=-\alpha_{ji}\bar f_{ji}.
\end{equation*}
The correction therefore cancels pairwise when summed over the full nodal graph. For a closed system with homogeneous Neumann data, summing~\eqref{Matrix-form:FCT-fully-discrete} gives
\begin{equation*}
 \sum_i m_i s(p_i^{n+1})=\sum_i m_i s_i^{n,\mathrm{FCT}}
 =\sum_i m_i s(p_i^n).
\end{equation*}

The bounded datum $s^{n,\mathrm{FCT}}$ allows the admissibility argument for the low-order problem to be reused: whenever the low-order solve maps admissible water-content data and compatible boundary values to an admissible solution, the same property holds for~\eqref{eq:fct-low-order-with-corrected-data}. This is a conditional transfer of the low-order property, under its mesh, constitutive, and solvability assumptions, rather than a new proof of those assumptions for degenerate Richards problems~\cite{Forsyth1991,Forsyth1997,Oulhaj2018}. For the van Genuchten--Mualem law, every finite pressure already gives $s(p)\in[\theta_R,\theta_S]$. The nontrivial role of saturation limiting here is to keep the modified right-hand-side datum in this physical interval. It does not by itself impose local bounds on pressure head.

\section{Nonlinear solver}\label{sec:solver}

For $\Theta\in (0,1]$, both the high-order scheme and the FCT scheme require the solution of nonlinear algebraic systems at every time step. The nonlinearities enter through the storage function $s(p)$, the conductivity $\eta(p)$, and the dependence of the upwind matrix on the current pressure head. We use an $L$-scheme fixed-point iteration, which is known for its robustness and represents a well-established solver for discretizations of Richards' equation \cite{Slodicka2002,Pop2004,ListRadu2016}.

The residual of the high-order discretization \eqref{Matrix-form:ho-fully-discrete} is
\begin{equation}\label{eq:residual-ho}
  R(p)=\frac1{\dt}M\bigl(s(p)-s(p^n)\bigr)
  +\Theta A(p)u(p)+(1-\Theta)A(p^n)u(p^n).
\end{equation}
For a given limited saturation state $s^{n,\mathrm{FCT}}$, the
residual of the implicit FCT correction step \eqref{Matrix-form:FCT-fully-discrete} is
\begin{equation}\label{eq:residual-fct}
  \widetilde R(p)=\frac1{\dt}M_L\bigl(s(p)-s^{n,\mathrm{FCT}}\bigr)
  +\widetilde A(p)u(p).
\end{equation}
The formulas in Section~\ref{sec:fct} define a predictor-based formulation
in which $p^H$ is first obtained from the high-order system. The nodal
shock sensors, edge correction factors, limited antidiffusive fluxes,
and $s^{n,\mathrm{FCT}}$ are then computed and held fixed during the
final implicit solve.

If all correction factors equal one, the high-order predictor $p^H$
satisfies the final system. If the combined correction factor vanishes
on every edge, the final system reduces to the low-order scheme.
A monolithic variant of our limiting strategy would 
recompute the fluxes and correction factors at the current
iterate.
The predictor-corrector approach is preferred here because it leads to
milder nonlinearities.

We solve all nonlinear systems using a defect-correction/fixed-point iteration of the form
\begin{equation}\label{eq:defect-correction}
  p^{k+1}=p^k-J(p^k)^{-1}R_*(p^k),
\end{equation}
where $R_*$ denotes either $R$ or $\widetilde R$. Limited high-order contributions are treated as residual defects, whereas the matrix used for the correction is derived from a robust low-order operator \cite{KuzminTurek2002}. Compared with a Newton solve for the fully limited nonlinear residual, this strategy is easier to implement and avoids differentiating the limiter. Compared with an explicit correction, it keeps pressure recovery inside the coupled nonlinear solve. The iteration matrix is chosen as the robust low-order $L$-scheme matrix
\begin{equation}\label{eq:l-scheme}
  J(p^k)=\frac{L}{\dt}M_L+\widetilde A(p^k).
\end{equation}
The parameter $L$ is chosen so that $L> \tfrac{L_s}{2}$, where
\begin{equation*}
  L_s=\sup_p |s'(p)|
\end{equation*}
is a Lipschitz constant of the storage function. The iteration does not require derivatives of the nonlinear saturation and conductivity functions. The term $\tfrac{L}{\dt}M_L$ provides a positive storage stabilization.

The convergence theory of List and Radu~\cite{ListRadu2016} assumes that $s$ is monotonically increasing and Lipschitz continuous, that $\eta$ is Lipschitz continuous and uniformly bounded away from zero and infinity, and that the discrete pressure gradients remain bounded. Under these assumptions, the $L$-scheme converges linearly for $L>\tfrac{L_s}{2}$ and sufficiently small time steps. Within the admissible parameter range of that analysis, the contraction estimate improves as $L$ decreases or $\Delta t$ increases. Earlier papers~\cite{Slodicka2002,Pop2004} use $L\ge L_s$. The condition $L>\tfrac{L_s}{2}$ also appears in related variants~\cite{Seus2018,MitraPop2019}. The existing theory does not cover the present defect-correction iteration, but we adopt $L>\tfrac{L_s}{2}$ as a heuristic choice that led to convergence in all our tests. In practice, the $L$-scheme matrix~\eqref{eq:l-scheme} is also attractive because the same matrix structure can be used for the high-order predictor step and the FCT update.

In each nonlinear iteration, linear systems with the low-order matrix~\eqref{eq:l-scheme} are solved by a preconditioned Krylov method. In each time step, the $L$-scheme iteration is stopped when
\begin{equation}\label{eq:stopping-criterion}
\|p^{k+1}-p^{k}\|_{L^2}<\mathrm{tol}\,\|p^{k+1}\|_{L^2},\qquad \mathrm{tol}=10^{-12}.
\end{equation}
As in other fixed-point solvers for nonlinear monotone discretizations, Anderson acceleration \cite{Kuzmin2012ConvergenceAcceleration,LipnikovSvyatskiyVassilevski2013,WalkerNi2011} may be used as a black-box acceleration device when the basic iteration is contractive but slow. In the present formulation this acceleration can be added without differentiating the limiter.

\section{Numerical experiments}\label{sec:numerics}

This section assesses the accuracy, robustness, and bound-preserving behavior of the proposed implicit FCT method. The first test is a manufactured two-dimensional problem with an exact solution and is used to verify convergence. The remaining one-dimensional infiltration tests are standard benchmarks for Richards' equation and are closely related to the examples considered by Barua et al.~\cite{Barua2026}. They contain steep wetting fronts, strong variation of the hydraulic conductivity, and regimes in which unrestricted high-order Galerkin approximations may produce nonphysical oscillations. These examples are therefore well suited for comparing the low-order, high-order, and implicit FCT discretizations.

The implementation is based on the open-source C++ finite element library MFEM \cite{mfem-web,mfem-2021,mfem-2024}. One-dimensional profiles and convergence data are post-processed with MATLAB \cite{MATLAB}. Unless stated otherwise, the nonlinear systems of fully discrete problems are solved using the defect-correction/$L$-scheme iteration described in Section~\ref{sec:solver}.

The numerical comparisons include the standard Galerkin method \eqref{Matrix-form:ho-fully-discrete}, the low-order upwind method \eqref{Matrix-form:lo-fully-discrete}, and the implicit FCT method \eqref{Matrix-form:FCT-fully-discrete}. The low-order method is used as a monotone but diffusive reference. The Galerkin method represents the unlimited high-order approximation and illustrates the resolution attainable in smooth regions, but it may violate admissible bounds near steep fronts. The purpose of the FCT correction is to retain the robustness of the low-order method while restoring high-order resolution subject to the limiting constraints.

\subsection{Hornung--Messing problem}\label{subsec:hornung-messing}

The first test is the Hornung--Messing problem originally proposed in \cite{Brenner2014}, in the form used in \cite{Oulhaj2018}. Gravity is neglected, hence $u=p$. Since the exact solution does not satisfy homogeneous Neumann boundary conditions, the exact pressure head is prescribed on the boundary of the unit square $\Omega=(0,1)^2$. The domain is discretized using a uniform square mesh with mesh size $h$. The nonlinear coefficients are
\begin{equation*}
  \eta(p)=
  \begin{cases}
    \dfrac{2}{1+p^2}, & p<0,\\[0.4em]
    2, & p\ge 0,
  \end{cases}
  \qquad
  s(p)=
  \begin{cases}
    \dfrac{\pi^2}{2}-2\arctan^2(p), & p<0,\\[0.4em]
    \dfrac{\pi^2}{2}, & p\ge 0.
  \end{cases}
\end{equation*}
The exact solution is
\begin{equation*}
  p_{\rm ex}(x,y,t)=
  \begin{cases}
    -\dfrac{x-y-t}{2}, & x-y-t<0,\\[0.6em]
    -\tan\!\left(\dfrac{\exp(x-y-t)-1}{\exp(x-y-t)+1}\right), & x-y-t\ge 0,
  \end{cases}
\end{equation*}
for $(x,y)\in\Omega$ and $t\in(0,T]$, with final time $T=0.05$. The global bounds of this water-content law are $s^{\min}=0$ and $s^{\max}=\pi^2/2$, which replace the van Genuchten--Mualem bounds in~\eqref{Limiter: Zalesak global bounds}. We choose $L = \sup_p|s'(p)| \approx 1.6478$.

  This manufactured problem is used primarily as an accuracy test. In contrast to the infiltration examples below, it provides a known reference solution and allows the spatial convergence behavior of the schemes to be checked. The $L^2$-errors of the pressure head are evaluated on a sequence of uniformly refined meshes, using the time steps reported in the tables. For implicit Euler, $\dt$ is proportional to $h^2$, whereas for Crank--Nicolson, $\dt$ is proportional to $h$. Thus the formal temporal error is of order $h^2$ in both studies, and the tables assess the combined space--time error. 
  As in the convergence study of Barua et al.~\cite{Barua2026}, the relevant question is whether flux limiting preserves the accuracy of the high-order discretization in smooth parts of the solution while retaining the global water-content bounds. The FCT approximation is therefore compared with both the low-order scheme and the unlimited Galerkin method using the same nonlinear tolerance.
For implicit Euler, Table~\ref{tab:ex1 LO,Ho,FCT} shows that, after a nonasymptotic coarse-mesh regime, the low-order errors approach first-order convergence. The Galerkin and FCT errors decrease at approximately second order on the finer meshes. The Crank--Nicolson results in Table~\ref{tab:ex1 H0,FCT} show a similar trend, with smaller Galerkin errors and FCT errors of the same order of magnitude. These observations concern the reported coupled space--time refinements and do not constitute an independent verification of temporal order.

\begin{table}[!htbp]
\centering
\small
\begin{tabular}{c c|cc|cc|cc}
		\toprule
		\multicolumn{1}{c}{\multirow{2}{*}{$h$}} & \multicolumn{1}{c|}{\multirow{2}{*}{$\Delta t$}}&
		\multicolumn{2}{c|}{\textbf{Low-order}} & \multicolumn{2}{c|}{\textbf{Galerkin $\Theta=1$}}&
		\multicolumn{2}{c}{\textbf{FCT $\Theta=1$}}\\
		\cline{3-8}
		&& $\|e\|_{L^2}$ & Order & $\|e\|_{L^2}$ & Order & $\|e\|_{L^2}$ & Order \\
		\midrule
		2.50E-1 & 1.25E-2 & 1.10E-3 & - & 2.18E-4 & - & 6.75E-4 & -\\
		1.25E-1 & 3.13E-3 & 7.87E-4 &  0.49 & 7.98E-5 & 1.45 & 1.99E-4 & 1.76\\
		6.25E-2 & 7.81E-4 & 4.34E-4 &  0.86 & 1.84E-5 & 2.12 & 5.24E-5 & 1.93\\
		3.13E-2 & 1.95E-4 & 2.27E-4 &  0.93 & 5.24E-6 & 1.81 & 1.42E-5 & 1.88\\
		1.56E-2 & 4.88E-5 & 1.15E-4 &  0.98 & 1.01E-6 & 2.37 & 3.43E-6 & 2.05\\
		\bottomrule
\end{tabular}
\vspace{0.35cm}

\caption{$L^2$ error and convergence order for $\Theta=1$.}\label{tab:ex1 LO,Ho,FCT}
\end{table}

\begin{table}[!htbp]
\centering
\small
\begin{tabular}{c c|cc|cc}
		\toprule
		\multicolumn{1}{c}{\multirow{2}{*}{$h$}} & \multicolumn{1}{c|}{\multirow{2}{*}{$\Delta t$}}& \multicolumn{2}{c|}{\textbf{Galerkin $\Theta=0.5$}} & \multicolumn{2}{c}{\textbf{FCT $\Theta=0.5$}}\\
		\cline{3-6}
		&& $\|e\|_{L^2}$ & Order &  $\|e\|_{L^2}$ & Order \\
		\midrule
		2.50E-1 & 2.50E-2 & 1.22E-4 & - & 5.67E-4 & -\\
		1.25E-1 & 1.25E-2 & 5.72E-5 & 1.10 & 1.72E-4 & 1.72\\
		6.25E-2 & 6.25E-3 & 1.33E-5 & 2.10 & 4.65E-5 & 1.88\\
		3.13E-2 & 3.13E-3 & 4.15E-6 & 1.68 & 1.32E-5 & 1.82\\
		1.56E-2 & 1.56E-3 & 7.54E-7 & 2.46 & 3.29E-6 & 2.00\\
		\bottomrule
\end{tabular}
\vspace{0.35cm}

\caption{$L^2$ error and convergence order for $\Theta=0.5$.}\label{tab:ex1 H0,FCT}
\end{table}

\subsection{Celia et al.\ infiltration problem}\label{subsec:celia}

The second test is the one-dimensional infiltration problem of Celia et al.~\cite{Celia1990}. It describes downward infiltration into a vertical sand column of height $1\,\mathrm{m}$. This benchmark is a classical test for mass-conservative mixed-form discretizations of Richards' equation and was also used by Barua et al.~\cite{Barua2026} to demonstrate the effect of bound-preserving flux correction on a sharp wetting front. The van Genuchten--Mualem parameters are listed in Table~\ref{tab:celia-parameters}. For the $L$-scheme iterations, we choose $L= 0.1715>\tfrac{L_s}{2}$, where $L_s< 0.343$ is the supremum of $|s'(p)|$.
\begin{table}[!htbp]
\centering
\small
\begin{tabular}{cccccc}
\toprule
$\theta_S$ & $\theta_R$ & $n$ & $m$ & $\eta_S\,[\mathrm{m/day}]$ & $\alpha\,[1/\mathrm{m}]$\\
\midrule
0.368 & 0.102 & 2.0 & 0.5 & 7.967 & 3.35\\
\bottomrule
\end{tabular}
\vspace{0.35cm}

\caption{Soil parameters for the Celia et al.\ infiltration problem.}\label{tab:celia-parameters}
\end{table}
The initial pressure head is uniform, $p(z,0)=-10\,\mathrm{m}$. Dirichlet boundary conditions are prescribed as $p(0,t)=-10\,\mathrm{m}$ at the bottom and $p(1,t)=-0.75\,\mathrm{m}$ at the top. The final time is $T=24\,\mathrm{h}$. The imposed top pressure creates a steep infiltration front propagating into an initially dry column. This front is difficult to approximate because the hydraulic conductivity changes rapidly across a narrow transition region. 
\begin{figure}[!htbp]
\centering
\safeincludegraphics[width=0.80\linewidth]{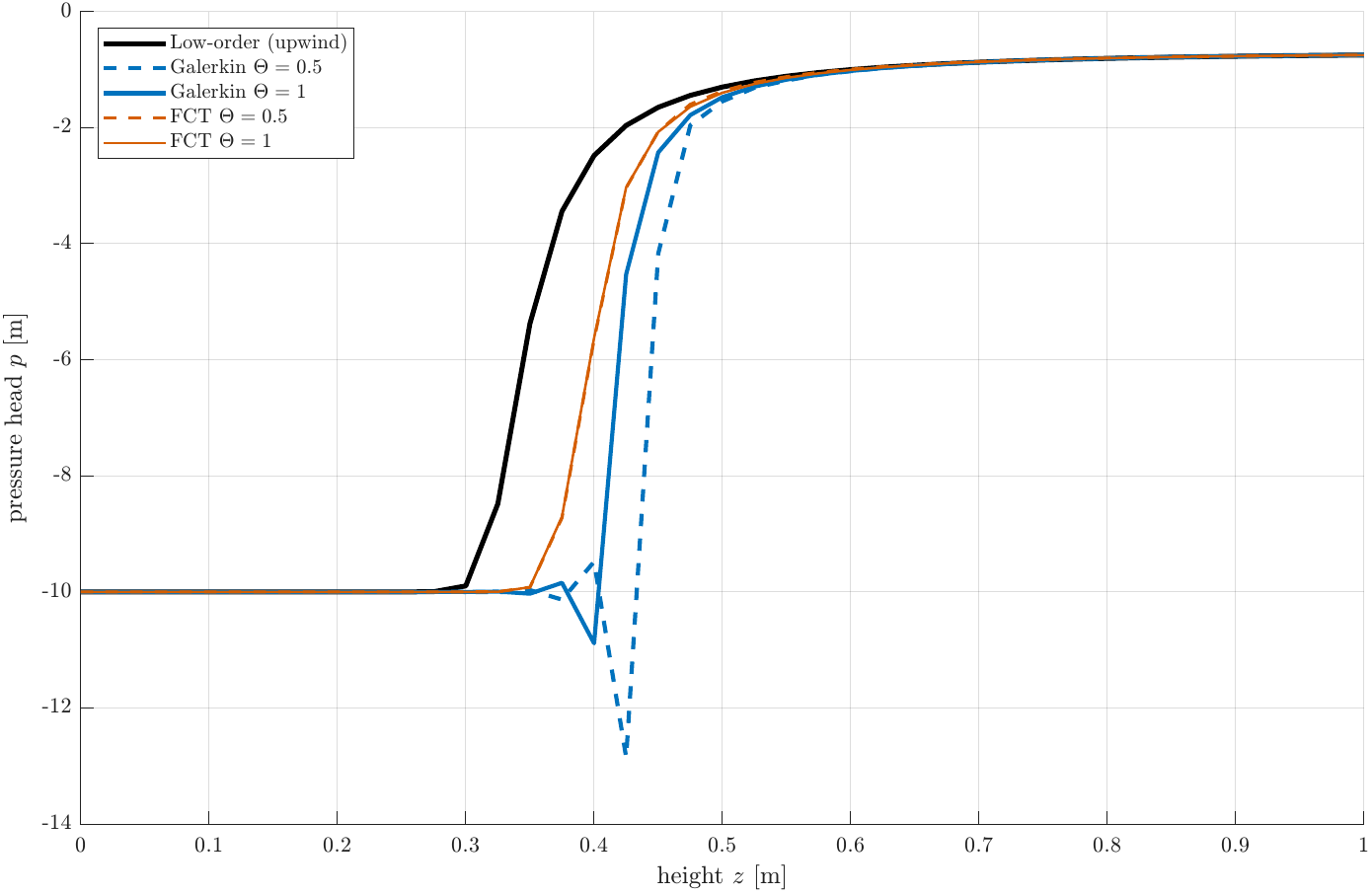}
\caption{Pressure head in the Celia et al.\ infiltration problem at $T=24\,\mathrm{h}$, computed with \mbox{$\Delta t=5400\,\mathrm{s}$} and \mbox{$\Delta z=0.025\,\mathrm{m}$}.}\label{fig:celia-24h}
\end{figure}
The pressure-head profiles in Figure~\ref{fig:celia-24h}, computed on the initial mesh with 41 nodes, show the expected qualitative behavior. The wetting front travels from the top boundary downward. The low-order method remains nonoscillatory but is visibly more diffusive near the front. The Galerkin solutions produce oscillations ahead of the front but resolve it more sharply. The FCT solutions are slightly more diffusive than the Galerkin solutions but show neither overshoots nor undershoots while resolving the front noticeably more sharply than the low-order solution. For both $\Theta=1$ and $\Theta=\tfrac{1}{2}$, the FCT solutions are nearly indistinguishable at the resolution of the plot, whereas the Galerkin solutions show clear differences in both the location of the front and the magnitude of the oscillations.

\subsection{Szymkiewicz sand-column problem}\label{subsec:szymkiewicz}

The final benchmark is the modified Szymkiewicz sand-column problem used by Barua et al.~\cite{Barua2026}, based on \cite{Szymkiewicz2009}. The domain is a short vertical column of length $0.2\,\mathrm{m}$. The initial pressure head is uniform, $p(z,0)=-7.5\,\mathrm{m}$. Dirichlet boundary conditions are prescribed as $p_{\rm top}=-0.075\,\mathrm{m}$ and $p_{\rm bottom}=-7.5\,\mathrm{m}$. The van Genuchten--Mualem parameters are listed in Table~\ref{tab:szymkiewicz-parameters}. For the $L$-scheme iterations, we choose $L=0.071035>\tfrac{L_s}{2}$, where $L_s<0.14207$ is the supremum of $|s'(p)|$.
\begin{table}[!htbp]
\centering
\small
\begin{tabular}{cccccc}
\toprule
$\theta_S$ & $\theta_R$ & $n$ & $m$ & $\eta_S\,[\mathrm{m/day}]$ & $\alpha\,[1/\mathrm{m}]$\\
\midrule
0.43 & 0.045 & 1.592 & 0.372 & 0.72 & 1.389\\
\bottomrule
\end{tabular}
\vspace{0.35cm}

\caption{Soil parameters for the modified Szymkiewicz sand-column problem.}\label{tab:szymkiewicz-parameters}
\end{table}
This test is more severe than the Celia benchmark because the domain is short and the pressure jump imposed at the top boundary produces a steep transient wetting front over a small spatial scale. The benchmark is therefore useful for assessing whether the limiter can prevent spurious oscillations without reducing the solution to the overly diffusive low-order approximation. 
\begin{figure}[!htbp]
\centering
\safeincludegraphics[width=0.49\linewidth]{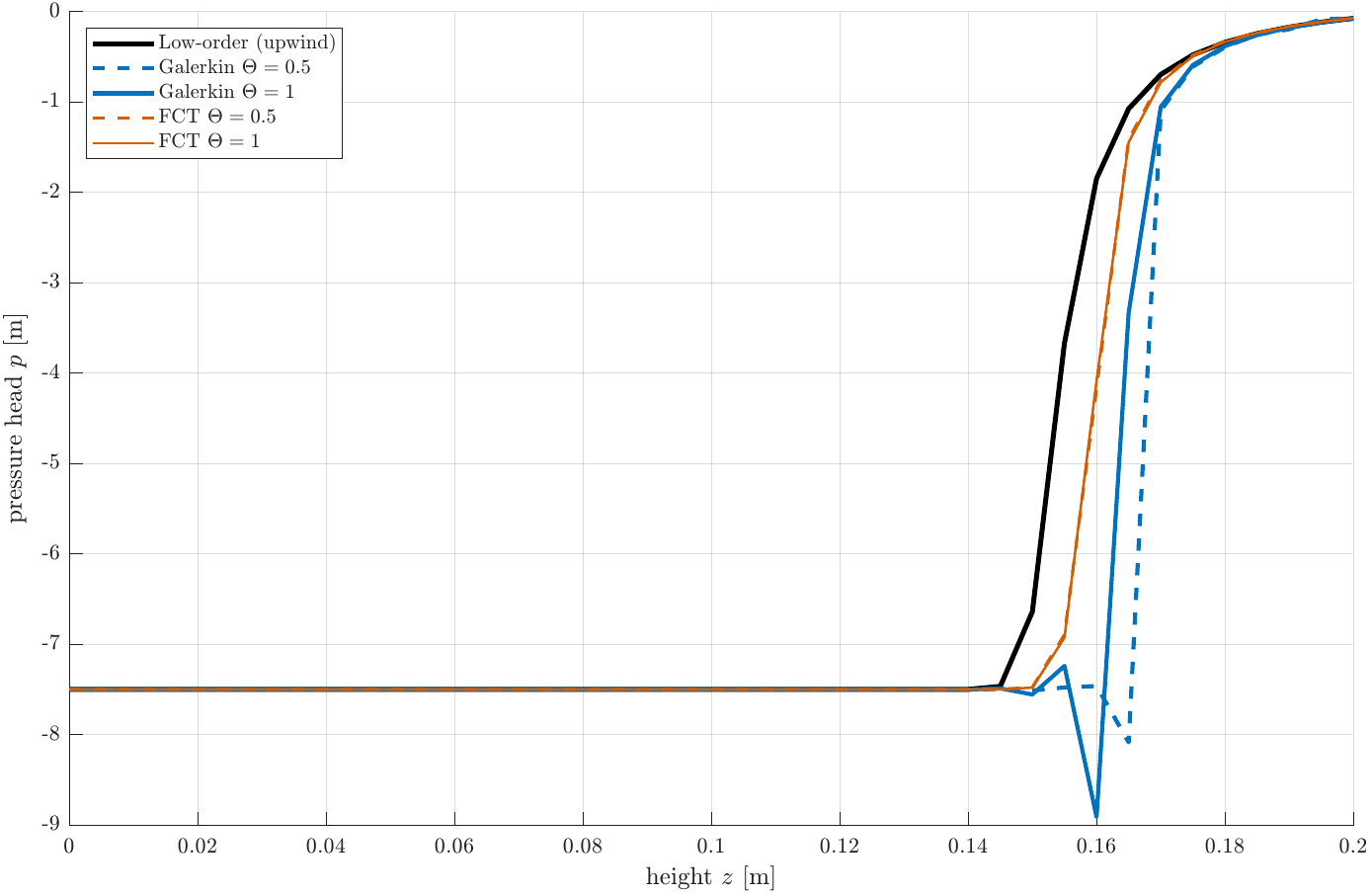}\hfill
  \safeincludegraphics[width=0.49\linewidth]{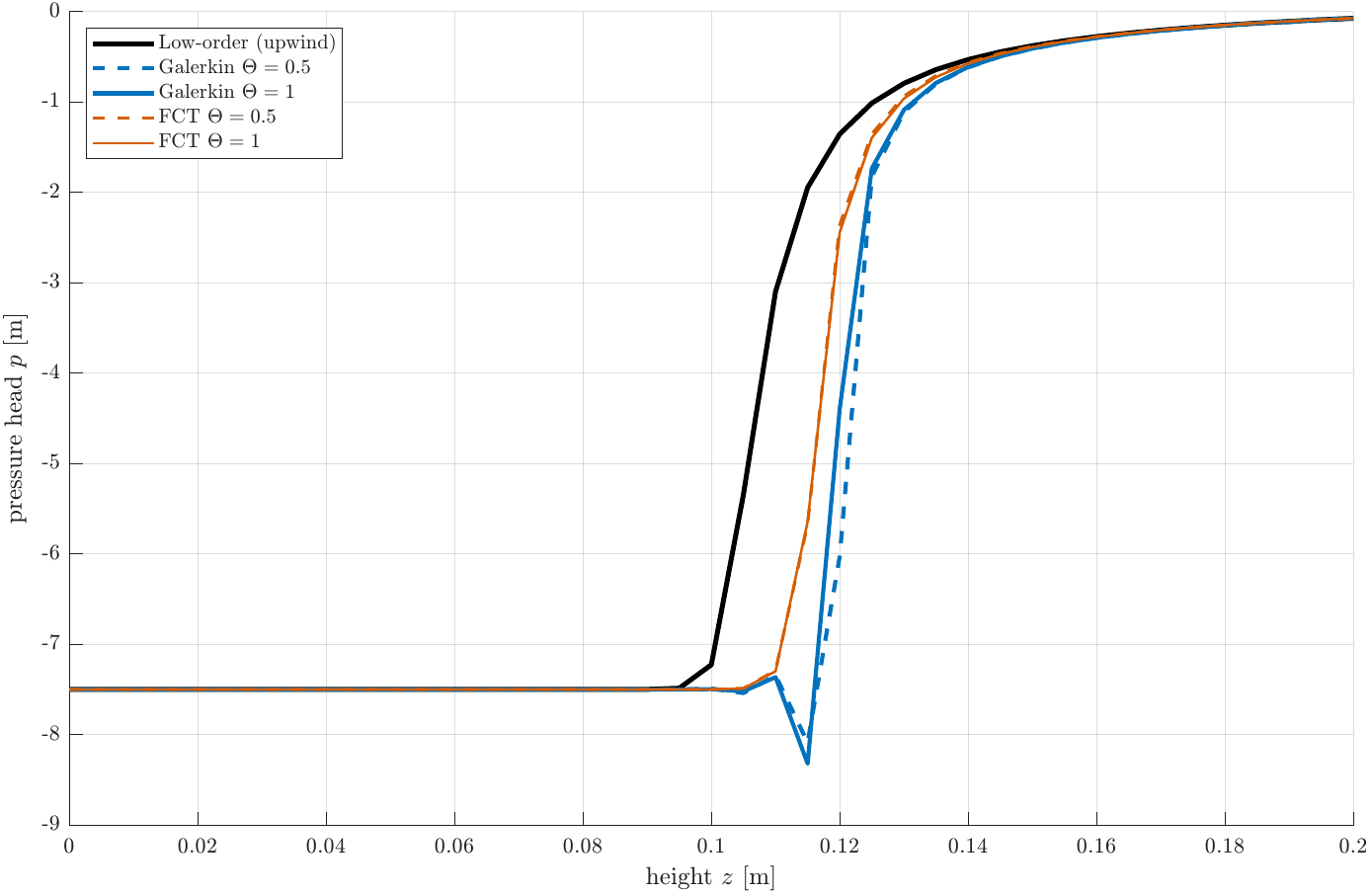}
\caption{Pressure head in the Szymkiewicz sand-column problem at $t=0.03\,\mathrm{h}$ (left) and $t=0.15\,\mathrm{h}$ (right), computed with \mbox{$\Delta t=0.00375\,\mathrm{h}$} and \mbox{$\Delta z=0.005\,\mathrm{m}$}.}\label{fig:szymkiewicz}
\end{figure}

Figure~\ref{fig:szymkiewicz} shows the pressure-head profiles at $t=0.03\,\mathrm{h}$ and $t=0.15\,\mathrm{h}$. The front advances from the top boundary into the column. The low-order upwind solution is nonoscillatory but the most diffusive. The high-order Galerkin solutions resolve the front more sharply but exhibit undershoots ahead of it. The FCT solutions are free of over- and undershoots. They are slightly more diffusive than the Galerkin solutions but clearly sharper than the low-order one. In addition, the FCT solutions for $\Theta=1$ and $\Theta=\tfrac{1}{2}$ are nearly indistinguishable at the resolution of the plot, whereas the Galerkin solutions differ noticeably.

\section{Conclusions}\label{sec:conclusions}
We presented an implicit flux-corrected transport method for the mixed form of Richards' equation. The method starts from a mass-lumped and upwinded low-order discretization that is robust for degenerate nonlinear flow problems. The difference between this method and a high-order continuous Galerkin discretization is decomposed into antisymmetric antidiffusive fluxes. Nodal-variation prelimiting aims to suppress spurious oscillations of the pressure head and uses the high-order predictor in the shock detector. A~Zalesak-type limiter then restricts the remaining fluxes so that the corrected water-content datum satisfies the prescribed global physical bounds. Since the limited fluxes remain antisymmetric, the correction is conservative. The nonlinear systems are solved by an $L$-scheme/defect-correction iteration based on the low-order upwind operator. This approach avoids differentiating the nonlinear constitutive functions and provides a robust iteration matrix for both the high-order defect correction and the FCT update. The numerical tests considered in this paper illustrate that the method reduces the excessive diffusion of the low-order scheme while preventing the oscillations that may occur in the unlimited Galerkin method.

Further work on implicit FCT schemes may investigate adaptive mesh refinement, fully monolithic limiters in which the flux correction is updated inside the nonlinear iteration, and anisotropic or heterogeneous media requiring nonlinear monotone low-order fluxes instead of the two-point operator used here. In particular, the nonlinear CVFE construction of Ait Hammou Oulhaj et al.~\cite{Oulhaj2018} suggests a promising way to extend the present implicit FCT framework beyond the classical mesh restrictions identified in~\cite{Forsyth1997}.

\begin{acknowledgement}
  This paper is dedicated to the memory of Professor Yuri A. Kuznetsov.
  Dmitri Kuzmin had the privilege of working with him at the University of Houston and remembers with deep gratitude his personal encouragement and kind support in career-related matters.
\end{acknowledgement}

\bibliographystyle{jnma-submission}
\bibliography{references}

@article{Richards1931,
	author = {Richards, L. A.},
	title = {Capillary Conduction of Liquids Through Porous Mediums},
	journal = {Physics},
	volume = {1},
	number = {5},
	pages = {318--333},
	year = {1931},
	issn = {0148-6349},
	doi = {10.1063/1.1745010}
}

@article{Farthing2017,
	author = {Farthing, Matthew W. and Ogden, Fred L.},
	title = {Numerical Solution of {Richards}' Equation: A Review of Advances and Challenges},
	journal = {Soil Sci. Soc. Amer. J.},
	volume = {81},
	number = {6},
	pages = {1257--1269},
	doi = {10.2136/sssaj2017.02.0058},
	year = {2017}
}

@article{Celia1990,
	title = {A General Mass-Conservative Numerical Solution for the Unsaturated Flow Equation},
	author = {Celia, Michael Anthony and Bouloutas, Efthimios T. and Zarba, Rebecca L.},
	year = {1990},
	doi = {10.1029/WR026i007p01483},
	volume = {26},
	pages = {1483--1496},
	journal = {Water Resour. Res.},
	issn = {0043-1397},
	publisher = {Wiley-Blackwell},
	number = {7}
}

@article{Forsyth1991,
  author  = {Forsyth, P. A.},
  title   = {A Control Volume Finite Element Approach to {NAPL} Groundwater Contamination},
  journal = {SIAM J. Sci. Statist. Comput.},
  volume  = {12},
  number  = {5},
  pages   = {1029--1057},
  year    = {1991},
  doi     = {10.1137/0912055}
}

@article{Forsyth1997,
	author = {Forsyth, P. A. and Kropinski, M. C.},
	title = {Monotonicity Considerations for Saturated--Unsaturated Subsurface Flow},
	journal = {SIAM J. Sci. Comput.},
	volume = {18},
	number = {5},
	pages = {1328--1354},
	year = {1997},
	doi = {10.1137/S1064827594265824}
}

@article{BELFORT2013202,
	title = {On Equivalent Hydraulic Conductivity for Oscillation-Free Solutions of {Richard's} Equation},
	journal = {J. Hydrol.},
	volume = {505},
	pages = {202--217},
	year = {2013},
	issn = {0022-1694},
	doi = {10.1016/j.jhydrol.2013.09.047},
	author = {Belfort, Benjamin and Younes, Anis and Fahs, Marwan and Lehmann, Fran{\c c}ois},
}

@article{Kees2008,
	title = {Locally Conservative, Stabilized Finite Element Methods for Variably Saturated Flow},
	journal = {Comput. Methods Appl. Mech. Engrg.},
	volume = {197},
	number = {51},
	pages = {4610--4625},
	year = {2008},
	issn = {0045-7825},
	doi = {10.1016/j.cma.2008.06.005},
	author = {Kees, Christopher E. and Farthing, Matthew W. and Dawson, Clint N.}
}

@article{Oulhaj2018,
  author  = {Ait Hammou Oulhaj, Ahmed and Canc{\`e}s, Cl{\'e}ment and Chainais-Hillairet, Claire},
  title   = {Numerical Analysis of a Nonlinearly Stable and Positive Control Volume Finite Element Scheme for {Richards}' Equation with Anisotropy},
  journal = {ESAIM Math. Model. Numer. Anal.},
  volume  = {52},
  number  = {4},
  pages   = {1533--1567},
  year    = {2018},
  doi     = {10.1051/m2an/2017012}
}

@article{Klausen2008,
  author  = {Klausen, Runhild Aae and Radu, Florin A. and Eigestad, Geir T.},
  title   = {Convergence of {MPFA} on Triangulations and for {Richards}' Equation},
  journal = {Internat. J. Numer. Methods Fluids},
  volume  = {58},
  number  = {12},
  pages   = {1327--1351},
  year    = {2008},
  doi     = {10.1002/fld.1787}
}

@article{DroniouLePotier2011,
  author  = {Droniou, J{\'e}r{\^o}me and Le Potier, Claude},
  title   = {Construction and Convergence Study of Schemes Preserving the Elliptic Local Maximum Principle},
  journal = {SIAM J. Numer. Anal.},
  volume  = {49},
  number  = {2},
  pages   = {459--490},
  year    = {2011},
  doi     = {10.1137/090770849}
}

@article{Cances2013,
  author  = {Canc{\`e}s, Cl{\'e}ment and Cathala, Maxime and Le Potier, Claude},
  title   = {Monotone Corrections for Generic Cell-Centered Finite Volume Approximations of Anisotropic Diffusion Equations},
  journal = {Numer. Math.},
  volume  = {125},
  number  = {3},
  pages   = {387--417},
  year    = {2013},
  doi     = {10.1007/s00211-013-0545-5}
}

@article{Schneider2017,
  author  = {Schneider, Martin and Ag{\'e}las, Laurent and Ench{\'e}ry, Guillaume and Flemisch, Bernd},
  title   = {Convergence of Nonlinear Finite Volume Schemes for Heterogeneous Anisotropic Diffusion on General Meshes},
  journal = {J. Comput. Phys.},
  volume  = {351},
  pages   = {80--107},
  year    = {2017},
  doi     = {10.1016/j.jcp.2017.09.003}
}

@article{Boris1973,
	title = {Flux-Corrected Transport. {I}. {SHASTA}, a Fluid Transport Algorithm That Works},
	journal = {J. Comput. Phys.},
	volume = {11},
	number = {1},
	pages = {38--69},
	year = {1973},
	issn = {0021-9991},
	doi = {10.1016/0021-9991(73)90147-2},
	author = {Boris, Jay P. and Book, David L.}
}

@article{Zalesak1979,
	title = {Fully Multidimensional Flux-Corrected Transport Algorithms for Fluids},
	journal = {J. Comput. Phys.},
	volume = {31},
	number = {3},
	pages = {335--362},
	year = {1979},
	issn = {0021-9991},
	doi = {10.1016/0021-9991(79)90051-2},
	author = {Zalesak, Steven T.}
}

@article{KuzminTurek2002,
	title = {Flux Correction Tools for Finite Elements},
	journal = {J. Comput. Phys.},
	volume = {175},
	number = {2},
	pages = {525--558},
	year = {2002},
	issn = {0021-9991},
	doi = {10.1006/jcph.2001.6955},
	author = {Kuzmin, Dmitri and Turek, Stefan}
}

@incollection{Kuzmin2012AFCI,
  author    = {Kuzmin, Dmitri},
  title     = {Algebraic Flux Correction {I}: Scalar Conservation Laws},
  booktitle = {Flux-Corrected Transport: Principles, Algorithms, and Applications},
  editor    = {Kuzmin, Dmitri and L{\"o}hner, Rainald and Turek, Stefan},
  edition   = {2},
  series    = {Scientific Computation},
  publisher = {Springer},
  address   = {Dordrecht},
  year      = {2012},
  pages     = {145--192},
  doi       = {10.1007/978-94-007-4038-9_6}
}

@book{Kuzmin2023,
	author = {Kuzmin, Dmitri and Hajduk, Hennes},
	year = {2023},
	title = {Property-Preserving Numerical Schemes for Conservation Laws},
	publisher = {World Scientific},
	address = {Singapore},
	isbn = {978-981-12-7818-1},
	doi = {10.1142/13466}
}

@misc{Barua2026,
	author = {Barua, Arnob and Kees, Christopher and Kuzmin, Dmitri},
	title = {Bound-Preserving Flux-Corrected Transport Methods for Solving {Richards}' Equation},
	year = {2026},
	note = {Preprint, arXiv:2604.14107v1},
	doi = {10.48550/arXiv.2604.14107}
}

@article{Genuchten1980,
	author = {van Genuchten, M. Th.},
	title = {A Closed-Form Equation for Predicting the Hydraulic Conductivity of Unsaturated Soils},
	journal = {Soil Sci. Soc. Amer. J.},
	volume = {44},
	number = {5},
	pages = {892--898},
	doi = {10.2136/sssaj1980.03615995004400050002x},
	year = {1980}
}

@article{Mualem1976,
	author = {Mualem, Yechezkel},
	title = {A New Model for Predicting the Hydraulic Conductivity of Unsaturated Porous Media},
	journal = {Water Resour. Res.},
	volume = {12},
	number = {3},
	pages = {513--522},
	doi = {10.1029/WR012i003p00513},
	year = {1976}
}

@article{Slodicka2002,
	author = {Slodi\v{c}ka, Mari\'{a}n},
	title = {A Robust and Efficient Linearization Scheme for Doubly Nonlinear and Degenerate Parabolic Problems Arising in Flow in Porous Media},
	journal = {SIAM J. Sci. Comput.},
	volume = {23},
	number = {5},
	pages = {1593--1614},
	year = {2002},
	doi = {10.1137/S1064827500381860}
}

@article{ListRadu2016,
  author  = {List, Florian and Radu, Florin A.},
  title   = {A Study on Iterative Methods for Solving {Richards}' Equation},
  journal = {Comput. Geosci.},
  volume  = {20},
  number  = {2},
  pages   = {341--353},
  year    = {2016},
  doi     = {10.1007/s10596-016-9566-3}
}

@article{WalkerNi2011,
  author  = {Walker, Homer F. and Ni, Peng},
  title   = {{Anderson} Acceleration for Fixed-Point Iterations},
  journal = {SIAM J. Numer. Anal.},
  volume  = {49},
  number  = {4},
  pages   = {1715--1735},
  year    = {2011},
  doi     = {10.1137/10078356X}
}

@article{LipnikovSvyatskiyVassilevski2013,
  author  = {Lipnikov, Konstantin and Svyatskiy, Daniil and Vassilevski, Yuri},
  title   = {{Anderson} Acceleration for Nonlinear Finite Volume Scheme for Advection--Diffusion Problems},
  journal = {SIAM J. Sci. Comput.},
  volume  = {35},
  number  = {2},
  pages   = {A1120--A1136},
  year    = {2013},
  doi     = {10.1137/120867846}
}

@misc{mfem-web,
	year = {2010},
	author = {Kolev, Tzanio and Dobrev, Veselin},
	title = {{MFEM}: Modular Finite Element Methods {[Software]}},
	howpublished = {\url{https://mfem.org}},
	doi = {10.11578/dc.20171025.1248}
}

@article{mfem-2021,
	title= {{MFEM}: A Modular Finite Element Methods Library},
	author = {Anderson, Robert and Andrej, Julian and Barker, Andrew and Bramwell, Jamie and Camier, Jean-Sylvain and
	Cerveny, Jakub and Dobrev, Veselin and Dudouit, Yohann and Fisher, Aaron and Kolev, Tzanio and Pazner, Will and
	Stowell, Mark and Tomov, Vladimir and Akkerman, Ido and Dahm, Johann and Medina, David and Zampini, Stefano},
	journal = {Comput. Math. Appl.},
	doi = {10.1016/j.camwa.2020.06.009},
	volume = {81},
	pages = {42-74},
	year = {2021}
}

@article{mfem-2024,
	title = {High-Performance Finite Elements with {MFEM}},
	author = {Andrej, Julian and Atallah, Nabil and B{\"a}cker, Jan-Phillip and Camier, Jean-Sylvain and
	Copeland, Dylan and Dobrev, Veselin and Dudouit, Yohann and Duswald, Tobias and
	Keith, Brendan and Kim, Dohyun and Kolev, Tzanio and Lazarov, Boyan and Mittal, Ketan and
	Pazner, Will and Petrides, Socratis and Shiraiwa, Syun'ichi and Stowell, Mark and Tomov, Vladimir},
	journal={Int. J. High Perform. Comput. Appl.},
	volume={38},
	number={5},
	pages={447-467},
	year={2024},
	doi={10.1177/10943420241261981}
}

@misc{MATLAB,
	year = {2022},
	author = {{The MathWorks Inc.}},
	title = {{MATLAB} Version: 9.13.0 ({R2022b})},
	publisher = {The MathWorks Inc.},
	url = {https://www.mathworks.com}
}

@article{Szymkiewicz2009,
	title= {Approximation of Internodal Conductivities in Numerical Simulation of One-Dimensional Infiltration, Drainage, and Capillary Rise in Unsaturated Soils},
	journal= {Water Resour. Res.},
	year= {2009},
	volume= {45},
	number= {10},
	doi= {10.1029/2008WR007654},
	author= {Szymkiewicz, Adam},
	pages = {W10403},
}

@article{CancesGuichard2016,
  author  = {Canc{\`e}s, Cl{\'e}ment and Guichard, Claire},
  title   = {Convergence of a Nonlinear Entropy Diminishing Control Volume Finite Element Scheme for Solving Anisotropic Degenerate Parabolic Equations},
  journal = {Math. Comp.},
  volume  = {85},
  number  = {298},
  pages   = {549--580},
  year    = {2016},
  doi     = {10.1090/mcom/2997}
}

@article{Pop2004,
  author  = {Pop, Iuliu Sorin and Radu, Florin Adrian and Knabner, Peter},
  title   = {Mixed Finite Elements for the {Richards}' Equation: Linearization Procedure},
  journal = {J. Comput. Appl. Math.},
  volume  = {168},
  number  = {1--2},
  pages   = {365--373},
  year    = {2004},
  doi     = {10.1016/j.cam.2003.04.008}
}

@article{MitraPop2019,
  author  = {Mitra, Koondanibha and Pop, Iuliu Sorin},
  title   = {A Modified {L}-Scheme to Solve Nonlinear Diffusion Problems},
  journal = {Comput. Math. Appl.},
  volume  = {77},
  number  = {6},
  pages   = {1722--1738},
  year    = {2019},
  doi     = {10.1016/j.camwa.2018.09.042}
}

@article{StokkeMitraStorvikBothRadu2023,
  author  = {Stokke, Jakob S. and Mitra, Koondanibha and Storvik, Erlend and Both, Jakub W. and Radu, Florin Adrian},
  title   = {An Adaptive Solution Strategy for {Richards}' Equation},
  journal = {Comput. Math. Appl.},
  volume  = {152},
  pages   = {155--167},
  year    = {2023},
  doi     = {10.1016/j.camwa.2023.10.020}
}

@article{Kuzmin2012ConvergenceAcceleration,
  author  = {Kuzmin, Dmitri},
  title   = {Linearity-Preserving Flux Correction and Convergence Acceleration for Constrained {Galerkin} Schemes},
  journal = {J. Comput. Appl. Math.},
  volume  = {236},
  number  = {9},
  pages   = {2317--2337},
  year    = {2012},
  doi     = {10.1016/j.cam.2011.11.019}
}

@article{Barrenechea2017,
	author = {Barrenechea, Gabriel R. and Burman, Erik and Karakatsani, Fotini},
	title = {Edge-Based Nonlinear Diffusion for Finite Element Approximations of Convection--Diffusion Equations and Its Relation to Algebraic Flux-Correction Schemes},
	journal = {Numer. Math.},
	volume = {135},
	number = {2},
	pages = {521--545},
	year = {2017},
	doi = {10.1007/s00211-016-0808-z}
}

@incollection{Brenner2014,
	title = {A Gradient Scheme for the Discretization of {Richards} Equation},
	author = {Brenner, Konstantin and Hilhorst, Danielle and Vu-Do, Huy-Cuong},
	booktitle = {Finite Volumes for Complex Applications VII--Elliptic, Parabolic and Hyperbolic Problems},
	address = {Cham},
	series = {Springer Proceedings in Mathematics \& Statistics},
	publisher = {Springer International Publishing},
	volume = {78},
	year = {2014},
	pages= {537--545},
	doi = {10.1007/978-3-319-05591-6_53}
}

@article{Seus2018,
	title = {A Linear Domain Decomposition Method for Partially Saturated Flow in Porous Media},
	journal = {Comput. Methods Appl. Mech. Engrg.},
	volume = {333},
	pages = {331--355},
	year = {2018},
	doi = {10.1016/j.cma.2018.01.029},
	author = {Seus, David and Mitra, Koondanibha and Pop, Iuliu Sorin and Radu, Florin Adrian and Rohde, Christian}
}

\enlargethispage{30pt}
\par\medskip\noindent\textbf{Author information.}\par\small
\noindent Lars Dielmann and Dmitri Kuzmin: Institute of Applied Mathematics (LS III), TU Dortmund University, Vogelpothsweg 87, 44227 Dortmund, Germany.\\
Corresponding author: Dmitri Kuzmin, e-mail: \href{mailto:kuzmin@math.tu-dortmund.de}{kuzmin@math.tu-dortmund.de}.

\noindent Christopher E. Kees: Department of Civil and Environmental Engineering, Louisiana State University, 3255 Patrick F. Taylor Hall, Baton Rouge, LA 70803, USA.
\end{document}